\documentclass[11pt]{article}
\usepackage[T1]{fontenc}
\usepackage[utf8]{inputenc}
\usepackage{lmodern}
\usepackage{amsmath,amssymb,amsthm,mathrsfs}
\usepackage{mathtools}
\usepackage[margin=1in]{geometry}
\usepackage{microtype}
\usepackage{parskip}
\usepackage{needspace}
\usepackage{xcolor}
\usepackage{tikz}
\usetikzlibrary{arrows.meta}
\usepackage{enumitem}
\usepackage[hidelinks,bookmarksnumbered=true]{hyperref}

\hypersetup{pdfauthor={Thang Pham, The Dung Tran, and Chun-Yen Shen},pdftitle={When does an n-point set look like a regular n-gon?}}
\newtheorem{theorem}{Theorem}[section]
\newtheorem{corollary}[theorem]{Corollary}
\newtheorem{lemma}[theorem]{Lemma}
\newtheorem{proposition}[theorem]{Proposition}
\newcommand{\R}{\mathbb R}
\newcommand{\T}{\mathbb T}
\DeclareMathOperator{\supp}{supp}
\DeclareMathOperator{\diam}{diam}
\DeclareMathOperator{\dist}{dist}
\newcommand{\eps}{\varepsilon}
\newcommand{\ball}{\overline B}
\newcommand{\HH}{d_{\mathrm H}}
\newcommand{\Darc}{D_{\mathrm{arc}}}
\newcommand{\sig}{\sigma_{\frac{1}{2}}}

\AddToHook{env/theorem/before}{\Needspace{4\baselineskip}}
\AddToHook{env/lemma/before}{\Needspace{4\baselineskip}}
\AddToHook{env/corollary/before}{\Needspace{4\baselineskip}}
\AddToHook{env/proposition/before}{\Needspace{4\baselineskip}}

\title{When does an $n$-point set look like a regular $n$-gon?}
\author{Thang Pham \and The Dung Tran\and Chun-Yen Shen}
\date{}

\begin{document}
\maketitle

\begin{abstract}
Let $P$ be a set of $n\ge3$ points in the plane, with diameter $L$.
Suppose that any two disks of equal radius centered at points of $P$
contain numbers of points of $P$ differing by at most $k$.
We prove that $P$ can be matched bijectively to the vertices of a
regular $n$-gon so that the distance between each matched pair is
at most $CL\frac{k+1}{n}$, where $C$ is an absolute constant.
The term $\frac{L}{n}$ is necessary even when $k=0$.
\end{abstract}
\tableofcontents
\section{Introduction}\label{sec:intro}
In this paper, we approach the question in the title from a measure-to-geometry
perspective and answer it in Corollary~\ref{cor:polygon}.

Let $\mu$ be a probability measure in the plane. We compare the
masses of disks of equal radius centered at points of $\supp\mu$
and study how differences between these masses control the geometry
of the support and the distribution of mass.

A nonzero Radon measure is \emph{uniformly distributed} if the mass
of every ball centered on its support depends only on the radius.
Kirchheim and Preiss~\cite[Proposition~2.4]{KP} classified such measures
with bounded planar support. If the support is infinite, it is a circle,
and the measure is a constant multiple of arclength. Finite examples
include the vertex sets of regular polygons and of two regular polygons
with the same number of vertices inscribed in a common circle,
with equal mass at each vertex.

We now consider measures for which disks of equal radius centered
on the support have nearly equal masses. We prove that, if each
point carries only a small mass, the support must be close to a
circle and the mass must be nearly uniformly distributed along it.
The finite examples above show why a condition on the mass at
individual points is necessary.

To state our result, let $S=\supp\mu$ be compact, let
$L=\diam S>0$, and let
\[
 b=\int x\,d\mu(x)
\]
be the \emph{barycenter} of $\mu$. For $p\in\R^2$ and $r\ge0$,
write
\[
 \ball(p,r)=\{x\in\R^2:|x-p|\le r\}.
\]
We measure the variation in disk masses by the
\emph{disk-mass discrepancy}
\[
 \eps(\mu)=
 \sup_{\substack{p,q\in S\\ r\ge0}}
 \bigl|\mu(\ball(p,r))-\mu(\ball(q,r))\bigr|.
\]
We also define
\[
 \alpha(\mu)=\sup_{p\in S}\mu(\{p\}),
\]
the largest mass carried by a single point. Thus, $\eps(\mu)=0$
precisely when $\mu$ is uniformly distributed, and $\alpha(\mu)=0$
precisely when $\mu$ is \emph{nonatomic}, meaning that every
singleton has mass zero.

We compare measures using the \emph{$L^\infty$-Wasserstein distance}.
A \emph{coupling} of probability measures $\mu$ and $\nu$ on
$\R^2$ is a probability measure on $\R^2\times\R^2$ with marginals
$\mu$ and $\nu$. Let $\Pi(\mu,\nu)$ denote the set of such couplings.
We define
\[
 W_\infty(\mu,\nu)=
 \inf_{\gamma\in\Pi(\mu,\nu)}
 \mathop{\mathrm{ess\,sup}}_{(x,y)}|x-y|,
\]
where the essential supremum is taken with respect to $\gamma$.
For uniform probability measures on two finite sets of the same
cardinality, $W_\infty$ is the smallest $R$ for which the points
can be matched bijectively with every matched pair at distance
at most $R$. The nontrivial direction follows from Hall's
marriage theorem.

For $r>0$, let $C_r=\{x\in\R^2:|x|=r\}$, and let $\sigma_r$
denote normalized arclength on $C_r$. For a measurable map
$\Phi$, the pushforward $\Phi_\#\mu$ is defined by
\[
 \Phi_\#\mu(A)=\mu(\Phi^{-1}(A)).
\]
In particular, $(x\mapsto b+x)_\#\sigma_{\frac{L}{2}}$
is normalized arclength on the circle centered at $b$
with radius $L/2$.

For point masses and normalized arclength measures on
concentric circles, respectively, we have
\[
 W_\infty(\delta_p,\delta_q)=|p-q|,
 \qquad
 W_\infty(\sigma_r,\sigma_s)=|r-s|.
\]
Figure~\ref{fig:w-infty-examples} below illustrates these examples
together with the finite matching interpretation.

\begin{figure}[!htbp]
\begingroup
\color{black}
\centering
\begin{minipage}[t]{0.29\linewidth}
\centering
\small\strut (a) Point masses\par\smallskip
\begin{tikzpicture}[x=1cm,y=1cm,draw=black,text=black,
    every node/.style={font=\small},
    pair/.style={-{Stealth[length=1.7mm,width=1.2mm]},line width=0.65pt,
                 shorten <=3.5pt,shorten >=3.5pt}]
\path[use as bounding box] (-0.35,-1.15) rectangle (3.55,1.90);
\draw[pair] (0,0.35) -- node[above=5pt] {$|p-q|$} (3.2,0.35);
\fill (0,0.35) circle[radius=2.5pt];
\draw[fill=white,line width=0.8pt] (3.2,0.35) circle[radius=2.5pt];
\node[below=5pt] at (0,0.35) {$p$};
\node[below=5pt] at (3.2,0.35) {$q$};
\end{tikzpicture}\par
\small $W_\infty(\delta_p,\delta_q)=|p-q|$
\end{minipage}\hfill
\begin{minipage}[t]{0.38\linewidth}
\centering
\small\strut (b) Finite matching\par\smallskip
\begin{tikzpicture}[x=0.9cm,y=0.9cm,draw=black,text=black,
    every node/.style={font=\small},
    pair/.style={-{Stealth[length=1.7mm,width=1.2mm]},line width=0.65pt,
                 shorten <=3.5pt,shorten >=3.5pt}]
\path[use as bounding box] (-0.65,-0.6) rectangle (5.55,2.78889);
\draw[pair] (0,0) -- node[left=5pt] {$1$} (0,1);
\draw[pair,line width=1.15pt] (1,0) -- node[above=5pt] {$2$} (3,0);
\draw[pair] (4,1) -- node[above left=2pt] {$\sqrt{2}$} (5,2);
\foreach \x/\y in {0/0,1/0,4/1}
  \fill (\x,\y) circle[radius=2.5pt];
\foreach \x/\y in {0/1,3/0,5/2}
  \draw[fill=white,line width=0.8pt] (\x,\y) circle[radius=2.5pt];
\end{tikzpicture}\par
\small $W_\infty=\max\{1,2,\sqrt{2}\}=2$
\end{minipage}\hfill
\begin{minipage}[t]{0.29\linewidth}
\centering
\small\strut (c) Concentric circles\par\smallskip
\begin{tikzpicture}[x=1cm,y=1cm,draw=black,text=black,
    every node/.style={font=\small},
    radial/.style={-{Stealth[length=1.4mm,width=1mm]},line width=0.55pt,
                   shorten <=1pt,shorten >=1pt}]
\path[use as bounding box] (-1.65,-1.40) rectangle (1.65,1.65);
\draw[line width=0.85pt] (0,0) circle[radius=0.63];
\draw[line width=0.85pt,densely dashed] (0,0) circle[radius=1.16];
\foreach \a in {0,45,90,135,180,225,270,315}
  \draw[radial] (\a:0.63) -- (\a:1.16);
\draw[line width=0.4pt] (0,0) -- (20:0.63);
\node at (0.29,0.23) {$r$};
\draw[line width=0.4pt] (0,0) -- (290:1.16);
\node at (0.12,-0.82) {$s$};
\end{tikzpicture}\par
\small $W_\infty(\sigma_r,\sigma_s)=|r-s|$
\end{minipage}
\refstepcounter{figure}
\par\smallskip{\small Figure~\thefigure\par}
\label{fig:w-infty-examples}
\endgroup
\end{figure}

Our main theorem bounds its distance from $\mu$ linearly in
$\eps(\mu)$ and $\alpha(\mu)$.

\begin{theorem}\label{thm:main}
Let $\mu$ be a compactly supported probability measure on $\R^2$
with barycenter $b$ and support of diameter $L>0$.
There is an absolute constant $C$ such that
\begin{equation}\label{eq:main}
 W_\infty\bigl(\mu,(x\mapsto b+x)_\#\sigma_{\frac{L}{2}}\bigr)
 \le CL\bigl(\eps(\mu)+\alpha(\mu)\bigr).
\end{equation}
\end{theorem}

Both terms in \eqref{eq:main} have optimal order. Examples will be provided in Section~\ref{sec:sharpness}.

The $W_\infty$ estimate also controls the \emph{Hausdorff distance}
between the support and the circle, by \eqref{eq:support-transport} below.
For nonempty compact sets $A,B$, this distance is defined by
\[
 \HH(A,B)=\max\left\{\sup_{x\in A}\dist(x,B),\sup_{y\in B}\dist(y,A)\right\}.
\]

Taking $r=0$ in the definition of $\eps(\mu)$ gives
\[
 \alpha(\mu)\le\eps(\mu)+|S|^{-1},
\]
where $|S|$ denotes the cardinality of $S$, with the convention
$|S|^{-1}=0$ when $S$ is infinite. Substituting this bound into
Theorem~\ref{thm:main} gives the estimate below.

We call a compactly supported planar probability measure
\emph{normalized} if its barycenter is zero and its support
has diameter one. For normalized measures whose support cardinalities
tend to infinity, the following corollary shows that vanishing
disk-mass discrepancy is equivalent to Hausdorff convergence of the
supports to $C_{\frac{1}{2}}$ and \emph{weak convergence} of the measures
to $\sig$. We write $\rightharpoonup$ for weak convergence
of probability measures, that is, convergence of integrals against
every bounded continuous function.

\begin{corollary}\label{cor:measures}
Let $\mu_j$ be planar probability measures with barycenter zero
and compact supports $S_j$ of diameter one.
Then, for an absolute constant $C$,
\[
 W_\infty(\mu_j,\sig)
 \le C\bigl(\eps(\mu_j)+|S_j|^{-1}\bigr).
\]
If $|S_j|\to\infty$, the following conditions are equivalent.
\begin{enumerate}[label=\textup{(\roman*)},leftmargin=*,nosep]
\item $\eps(\mu_j)\to0$.
\item $W_\infty(\mu_j,\sig)\to0$.
\item $\HH(S_j,C_{\frac{1}{2}})\to0$ and
      $\mu_j\rightharpoonup\sig$.
\end{enumerate}
\end{corollary}

For a nonempty finite set $P$, let
$\mu_P$ denote the \emph{uniform probability measure} on $P$, which
assigns mass $\frac{1}{|P|}$ to each point. Theorem~\ref{thm:main},
together with the angular estimate in its proof, gives a matching
to a regular polygon.

\begin{corollary}\label{cor:polygon}
Let $P\subset\R^2$ consist of $n\ge3$ distinct points, with diameter $L$ and centroid $b$. Suppose that for some $k\ge0$,
\[
 \bigl|\,|P\cap\ball(p,r)|-|P\cap\ball(q,r)|\,\bigr|\le k
       \qquad(p,q\in P,\ r\ge0).
\]
There is a regular $n$-gon centered at $b$ with circumradius $\frac{L}{2}$ and a bijection $p_j\longleftrightarrow v_j$ from $P$ to its vertices such that
\begin{equation}\label{eq:matching}
        \max_{1\le j\le n}|p_j-v_j|\le CL\,\frac{k+1}{n}
\end{equation}
for an absolute constant $C$. If $b\notin P$, the bijection may be chosen in cyclic order about $b$, with arbitrary ordering among points of the same angle.
\end{corollary}

For bounded $k$, the bound in \eqref{eq:matching}
has optimal order in $n$. The examples in Section~\ref{sec:sharpness}
show that an error of order $L/n$ is necessary even when $k=0$.

The main difficulty in proving Theorem~\ref{thm:main} is to rule out
concentration near a finite configuration. Even when
$\alpha(\mu_j)\to0$, a weak limit of the measures $\mu_j$ may have
atoms. In Lemma~\ref{lem:qual}, we show that such finite limiting
configurations cannot occur when $\eps(\mu_j)\to0$, using two
successive rescalings that lead to incompatible directional
constraints. This qualitative result is then used in
Lemma~\ref{lem:small-disk} to obtain a linear bound for the mass
of sufficiently small disks in terms of $\eps(\mu)+\alpha(\mu)$.
Comparing disk masses with arc masses and using an angular
transport argument completes the proof of Theorem~\ref{thm:main}.

A second question concerns uniformly distributed measures
without the assumption of bounded support. A Radon measure is
\emph{homogeneous} if the Euclidean isometries preserving it act
transitively on its support.

Note that every homogeneous Radon measure is uniformly distributed.
Conversely, Kirchheim and Preiss~\cite[Proposition~2.4 and
Remark~2.5]{KP} proved that every uniformly distributed measure
in the plane with bounded support is homogeneous.
They asked whether there exists a uniformly distributed measure
in the plane that is not homogeneous.
Any such measure must have unbounded support.

For a locally finite set $P$, its \emph{counting measure}
assigns mass $|A\cap P|$ to each Borel set $A$.
Laurain and Petrache~\cite[Question~2(2)]{LP} posed the same existence
question for counting measures in the plane.

A set $P\subset\mathbb R^2$ is \emph{periodic}
if there exist two linearly independent vectors
$u,v\in\mathbb R^2$ such that
\[
 P+mu+nv=P \qquad\text{for all }m,n\in\mathbb Z.
\]
The following proposition answers both questions.

\begin{proposition}\label{prop:nonhomogeneous-plane}
There is a uniformly distributed counting measure on a periodic subset of $\mathbb Z^2$ whose measure-preserving Euclidean isometries do not act transitively on its support.
\end{proposition}

The support is one color class in a coloring of the square lattice studied by Axenovich~\cite{Ax}. A quarter-turn argument shows that its disk counts agree at every radius, while the arrangements of nearest neighbors distinguish two isometry orbits. We give the construction and its relation to the earlier work in Section~\ref{sec:homogeneity}.

The relation between ball masses and the geometry of supports
has also been studied in the theory of uniform measures and
related regularity problems
\cite{Preiss,KowalskiPreiss,DavidKenigToro,Tolsa,Nimer,EngelsteinGuillenMola}.
Further background comes from uniform distribution and
geometric discrepancy
\cite{KuipersNiederreiter,BeckChen,Matousek},
and from the geometry of discrete sets
\cite{Laczkovich,BuragoKleiner}.
The transport and matching aspects of our results can be placed
in the broader context of optimal transport and quantitative
geometric matching
\cite{AKT,LeightonShor,Talagrand,ChampionDePascaleJuutinen,
DelonSalomonSobolevski,GarciaTrillosSlepcev,JylhaRajala,Villani}.

\paragraph{Notation.}
\leavevmode
For a normalized $\mu$, we abbreviate $\eps(\mu)$ and $\alpha(\mu)$ to $\eps$ and $\alpha$. Write
\[
 R=\left(\int |z|^2\,d\mu(z)\right)^{\frac{1}{2}},
 \qquad Q(r)=\sup_{p\in S}\mu(\ball(p,r)).
\]

For $p\in S$, let $\nu_p$ denote the \emph{squared-distance distribution}, the pushforward of $\mu$
under the map $z\mapsto |p-z|^2$. Thus,
\[
\nu_p([0,t])=\mu(\ball(p,\sqrt{t})),\qquad t\ge0.
\]
For a measurable set $T\subset S$ of positive mass, the \emph{conditional measure} on $T$ is $\mu|_T/\mu(T)$ and its barycenter is $c_T=\mu(T)^{-1}\int_T z\,d\mu(z)$.

For $p\ne0$, write $\arg p$ for its angle in $\T=\R/(2\pi\mathbb Z)$, equipped with the distance given by the smaller angle between two points. We write $I(\theta,t)$ for the closed arc of angular radius $0\le t\le\pi$ centered at $\theta$ and $|I|$ for the length of an arc $I$. The \emph{arc discrepancy} of a probability measure $\lambda$ on $\T$ is
\[
  \Darc(\lambda)=\sup_{I}\left|\lambda(I)-\frac{|I|}{2\pi}\right|,
\]
where $I$ ranges over all half-open arcs. We use $|P|$ for the cardinality of a finite set $P$ and $|I|$ for the length of an interval or arc $I$. Throughout, $C$ denotes a positive constant that may change
from one inequality to the next. Constants are absolute unless a
dependence is indicated.

\section{Proof of Theorem~\ref{thm:main}}\label{sec:proof}
The similarity $x\mapsto\frac{x-b}{L}$ preserves disk-mass discrepancies
and singleton masses and divides transport distances by $L$.
We may therefore work with normalized measures. Since
\[
 |p|=\left|\int(p-z)\,d\mu(z)\right|\le1
 \qquad(p\in S),
\]
all normalized supports lie in the closed unit disk.

We use compactness to pass to limits in comparisons of disk masses,
and geometric estimates to control the mass of small disks.
Together, these estimates give bounds on the masses of arcs after radial
projection. The coupling estimate below then converts these bounds into
the required $W_\infty$ estimate.

\subsection{Compactness and coupling estimates}\label{sec:prelim}

\paragraph{Compactness and squared-distance distributions.}
\leavevmode
The nonempty compact subsets of a compact metric space are sequentially compact in Hausdorff distance. Every sequence of probability measures on a compact metric space also has a weakly convergent subsequence \cite[Theorem~5.1]{Bill}. We shall use the open- and closed-set inequalities for weak convergence \cite[Theorem~2.1]{Bill}: if $\mu_j\rightharpoonup\mu$, then
\[
\mu(G)\le \liminf_{j\to\infty}\mu_j(G)
\quad\text{for every open set }G,
\]
and
\[
\limsup_{j\to\infty}\mu_j(A)\le\mu(A)
\quad\text{for every closed set }A.
\]

Suppose that $p_j\to p$ and $\mu_j\rightharpoonup\nu$, with all measures supported on a fixed compact set. We first show that the squared-distance distributions centered at $p_j$ converge weakly to the squared-distance distribution centered at $p$ under $\nu$. For any continuous function $f$, uniform continuity on the bounded range of squared distances gives
\[
 \sup_{z\in\supp\mu_j}
 \bigl|f(|p_j-z|^2)-f(|p-z|^2)\bigr|\longrightarrow0.
\]
Moreover,
\[
\begin{aligned}
&\left|
\int f(|p_j-z|^2)\,d\mu_j(z)
-\int f(|p-z|^2)\,d\nu(z)
\right|\\
&\qquad\le
\sup_{z\in\supp\mu_j}
\bigl|f(|p_j-z|^2)-f(|p-z|^2)\bigr|\\
&\qquad\quad+
\left|
\int f(|p-z|^2)\,d\mu_j(z)
-\int f(|p-z|^2)\,d\nu(z)
\right|.
\end{aligned}
\]
The first term tends to zero by uniform continuity and the second by weak convergence. This proves the claimed convergence of the squared-distance distributions.

If the limiting distribution function is continuous, the distribution functions converge uniformly. To see this, let $F_j$ and $F$ denote the distribution functions of the squared-distance distributions and their weak limit, respectively. Fix $\eta>0$ and partition their common bounded range into finitely many intervals on each of which $F$ varies by at most $\eta$. Since $F$ is continuous, weak convergence gives $F_j(t)\to F(t)$ at every endpoint. Thus, for all sufficiently large $j$ and every partition interval $[a_0,a_1]$, monotonicity gives
\[
 F(a_0)-\eta\le F_j(a_0)
 \le F_j(t)\le F_j(a_1)\le F(a_1)+\eta
 \qquad (a_0\le t\le a_1).
\]
Since $F(a_1)-F(a_0)\le\eta$ and $F(a_0)\le F(t)\le F(a_1)$, it follows that
\[
 F(t)-2\eta\le F_j(t)\le F(t)+2\eta.
\]
The same estimate holds on every partition interval. Outside the common range the distribution functions agree, so
\[
 \sup_{t\in\mathbb R}|F_j(t)-F(t)|\le 2\eta
\]
for all sufficiently large $j$. Since $\eta>0$ is arbitrary, the convergence is uniform.

\paragraph{Transport on the circle.}
\leavevmode
Cutting the circle at a point of zero mass allows us to construct a coupling using quantiles. The following estimate uses the one-dimensional monotone coupling of Santambrogio~\cite[Definition~2.1 and Proposition~2.2]{Sant}.

\begin{lemma}\label{lem:quantile}
Every probability measure $\lambda$ on $\T$ admits a coupling with uniform angular measure whose angular displacement is at most $2\pi\Darc(\lambda)$ almost everywhere with respect to the coupling.
\end{lemma}

\begin{proof}
A probability measure has at most countably many atoms. We may therefore cut $\T$ at a point of zero $\lambda$-mass and assign it coordinate zero in $[0,2\pi)$.

Let $F(t)=\lambda([0,t])$ for $0\le t<2\pi$ and $F(2\pi)=1$. Since the cut point has zero mass, $\lambda([0,t])=\lambda((0,t])$. Approximation by half-open arcs gives
\[
 \left|F(t)-\frac{t}{2\pi}\right|\le\Darc(\lambda).
\]
For $0<u<1$, define the \emph{quantile}
\[
 F^{-1}(u)=\inf\{t:F(t)\ge u\}.
\]
Writing $t=F^{-1}(u)$, we have $F(t-)\le u\le F(t)$, where $F(t-)$ is the left limit and $F(0-)=0$. The preceding estimate, applied also at the left limit, gives
\[
 \frac{t}{2\pi}-\Darc(\lambda)
 \le F(t-)\le u\le F(t)
 \le \frac{t}{2\pi}+\Darc(\lambda).
\]
Consequently,
\[
 |F^{-1}(u)-2\pi u|\le2\pi\Darc(\lambda).
\]

Push forward Lebesgue measure $du$ on $(0,1)$ under the map
\[
 u\longmapsto\bigl(F^{-1}(u),2\pi u\bigr).
\]
Its first marginal is $\lambda$, because
\[
 \{u\in(0,1):F^{-1}(u)\le t\}
 =\{u\in(0,1):u\le F(t)\},
\]
and this set has Lebesgue measure $F(t)$. Its second marginal is uniform angular measure. The angular distance between coordinates $s,t\in[0,2\pi)$ is
\[
 \min\{|s-t|,\,2\pi-|s-t|\}\le |s-t|.
\]
Hence, the quantile estimate bounds the angular displacement of this coupling by $2\pi\Darc(\lambda)$. This proves the lemma.
\end{proof}

We also use
\begin{equation}\label{eq:support-transport}
 \HH(\supp\mu,\supp\nu)\le W_\infty(\mu,\nu)
\end{equation}
for compactly supported probability measures. Indeed, if a coupling moves points by at most $r$ almost everywhere, the closed $r$-neighborhood of $\supp\nu$ has full $\mu$-mass and therefore contains $\supp\mu$. Interchanging the marginals and taking the infimum over $r$ proves \eqref{eq:support-transport}. In particular, the two support diameters differ by at most $2W_\infty(\mu,\nu)$.

\subsection{Radial concentration and directional width}
Comparing second moments first places the support near a circle.
We then compare squared distances to subsets selected by the same
interval from different centers. This gives the directional width
estimate used to exclude concentration in small clusters.

\begin{lemma}\label{lem:radial}
For a normalized probability measure $\mu$, one has
$\bigl||p|^2-R^2\bigr|\le\eps$ for every $p\in S$.
If $\eps\le\frac{1}{16}$, then $R$ and $|p|$ are bounded below by
an absolute positive constant and $\bigl||p|-R\bigr|\le2\eps$.
\end{lemma}
\begin{proof}
The zero barycenter and the diameter bound give
\[
 |p|^2+R^2=\int |p-z|^2\,d\mu(z)
 =\int_0^1\bigl(1-\mu(\ball(p,\sqrt t))\bigr)\,dt.
\]
Replacing $p$ by $q\in S$ changes the integrand by at most $\eps$.
Thus, $\bigl||p|^2-|q|^2\bigr|\le\eps$, and averaging in $q$
proves the first assertion.

At least one endpoint of a diameter has norm at least $\frac{1}{2}$.
Hence,
\[
 R^2\ge\frac{1}{4}-\eps,
 \qquad |p|^2\ge\frac{1}{4}-2\eps\quad(p\in S).
\]
When $\eps\le\frac{1}{16}$, these bounds imply $|p|+R\ge\frac{1}{2}$.
Therefore,
\[
 \bigl||p|-R\bigr|
 =\frac{\bigl||p|^2-R^2\bigr|}{|p|+R}\le2\eps.
\]
This proves the lemma.
\end{proof}

\begin{lemma}\label{lem:shell}
For every interval $J\subset\R$ and all $p,p'\in S$, one has
$|\nu_p(J)-\nu_{p'}(J)|\le2\eps$.
Let $X,T\subset S$, where $T$ is measurable and $\mu(T)>0$.
Suppose that a closed bounded interval $J$ satisfies
\[
 \{z\in S:|p-z|^2\in J\}=T\qquad(p\in X).
\]
Then
\begin{equation}\label{eq:shell}
 \mu(T)\bigl|\,|p-c_T|^2-|p'-c_T|^2\bigr|
 \le2\eps\,|J|\qquad(p,p'\in X).
\end{equation}
If $X$ is compact, $\mu(X)>0$, and
$\dist(X,S\setminus X)>\diam X$, the conditional measure on $X$
has disk-mass discrepancy at most $\eps/\mu(X)$.
\end{lemma}

\begin{proof}
Let $F_p$ be the distribution function of $\nu_p$.
By the definition of $\eps$,
\[
 |F_p(t)-F_{p'}(t)|\le\eps\qquad(t\in\R),
\]
and the same bound holds for the left limits.
For $J=[a_0,a_1]$, the identity
\[
 \nu_p(J)=F_p(a_1)-F_p(a_0-)
\]
therefore gives $|\nu_p(J)-\nu_{p'}(J)|\le2\eps$.
The other choices of endpoints follow in the same way, using the
appropriate values or one-sided limits. Unbounded intervals follow
by taking limits.

Now suppose that $J=[a_0,a_1]$ selects the same set $T$ from both
centers, and set $\xi=\nu_p-\nu_{p'}$.
Then $\nu_p(J)=\nu_{p'}(J)=\mu(T)$, so $\xi(J)=0$.
Fubini's theorem and the interval estimate give
\[
 \begin{aligned}
 \left|\int_J t\,d\xi(t)\right|
 &=\left|\int_J(a_1-t)\,d\xi(t)\right|\\
 &=\left|\int_{a_0}^{a_1}\xi([a_0,s])\,ds\right|
 \le2\eps\,|J|.
 \end{aligned}
\]
Expanding about the barycenter of $T$ yields
\[
 \int_T|p-z|^2\,d\mu(z)
 =\mu(T)|p-c_T|^2+\int_T|z-c_T|^2\,d\mu(z),
\]
because $\int_T(z-c_T)\,d\mu(z)=0$.
Subtracting the corresponding identity for $p'$ gives
\[
 \mu(T)\bigl(|p-c_T|^2-|p'-c_T|^2\bigr)
 =\int_J t\,d\xi(t),
\]
which proves \eqref{eq:shell}.

For the last assertion, the separation assumption implies that $X$
is relatively open in $S$, so it is the support of its conditional
measure. If $p,q\in X$ and $r\le\diam X$, then
\[
 \begin{aligned}
 &\left|
 \frac{\mu(\ball(p,r)\cap X)}{\mu(X)}
 -\frac{\mu(\ball(q,r)\cap X)}{\mu(X)}
 \right|\\
 &\qquad=
 \frac{|\mu(\ball(p,r))-\mu(\ball(q,r))|}{\mu(X)}
 \le\frac{\eps}{\mu(X)}.
 \end{aligned}
\]
If $r>\diam X$, both conditional disk masses are one.
This proves the discrepancy bound and completes the proof.
\end{proof}

For a set $X$ and a unit vector $e$, its \emph{width in direction $e$}
is $\sup_{p,p'\in X}|(p-p')\cdot e|$.
The next lemma controls this quantity in the direction joining two
barycenters. Its factor $sw$ will allow us to apply the estimate
at successively smaller scales.

\begin{lemma}\label{lem:width}
Let $\mu$ be a normalized planar probability measure with support $S$,
and let $\mathcal P$ be a finite partition of $S$ into nonempty compact
sets of diameter at most $w>0$ with pairwise distances greater than $w$.
Let $X\in\mathcal P$ and let $U$ be a union of members of $\mathcal P$
with $X\subset U$. Assume that $w\le s$, $\diam U\le s$, and every
point of $S\setminus U$ lies at distance greater than $4s$ from $U$.
For $U=S$, the last assumption is vacuous. Then
\begin{equation}\label{eq:qual-width}
 \sup_{p,p'\in X}|(p-p')\cdot(c_X-c_U)|
 \le\frac{(8|\mathcal P|+1)\eps}{\mu(X)}\,sw.
\end{equation}
\end{lemma}

\begin{proof}
Every member of $\mathcal P$ is relatively open in $S$ and therefore
has positive mass. Its barycenter is thus well-defined.
For each member $Y\subset U$, let $J_Y$ be the closed interval centered
at $|c_X-c_Y|^2$ with half-width $4sw$.
For $p\in X$ and $z\in Y$, both $|p-z|$ and $|c_X-c_Y|$ are at most
$s$, and
\[
 \bigl||p-z|-|c_X-c_Y|\bigr|
 \le |p-c_X|+|z-c_Y|\le2w.
\]
Consequently,
\[
 \bigl||p-z|^2-|c_X-c_Y|^2\bigr|
 \le2w\bigl(|p-z|+|c_X-c_Y|\bigr)\le4sw.
\]
Thus, $J_Y$ contains every squared distance from $X$ to $Y$.

Let $J$ be a connected component of the union of these intervals.
For every $p\in X$, it selects exactly the union of the members $Y$
whose intervals $J_Y$ lie in $J$. Indeed, intervals in different
components are disjoint. Points outside $U$ also cannot contribute,
because their squared distances from $p$ exceed $16s^2$, whereas
\[
 \sup J\le s^2+4sw\le5s^2.
\]
We may therefore apply Lemma~\ref{lem:shell} to each component and
sum the resulting second-moment estimates. Since
\[
 \sum_J|J|
 \le\sum_{\substack{Y\in\mathcal P\\Y\subset U}}|J_Y|
 \le8|\mathcal P|sw,
\]
we obtain
\[
 \mu(U)\bigl||p-c_U|^2-|p'-c_U|^2\bigr|
 \le16|\mathcal P|\eps\,sw.
\]
The interval $[0,w^2]$ selects exactly $X$ from either center,
by the separation of the partition members. A second application
of Lemma~\ref{lem:shell} gives
\[
 \mu(X)\bigl||p-c_X|^2-|p'-c_X|^2\bigr|
 \le2\eps w^2.
\]

Subtracting the two squared-distance increments yields
\[
 \begin{aligned}
 2(p-p')\cdot(c_X-c_U)
 &=\bigl(|p-c_U|^2-|p'-c_U|^2\bigr)\\
 &\quad-\bigl(|p-c_X|^2-|p'-c_X|^2\bigr).
 \end{aligned}
\]
Hence,
\[
 \begin{aligned}
 2|(p-p')\cdot(c_X-c_U)|
 &\le\frac{16|\mathcal P|\eps\,sw}{\mu(U)}
       +\frac{2\eps w^2}{\mu(X)}\\
 &\le\frac{(16|\mathcal P|+2)\eps}{\mu(X)}\,sw,
 \end{aligned}
\]
where we used $\mu(U)\ge\mu(X)$ and $w\le s$.
Dividing by $2$ and taking the supremum over $p,p'\in X$ proves
\eqref{eq:qual-width}. This completes the proof.
\end{proof}

\subsection{Comparison of arc masses}

The next lemma controls angular discrepancy by comparing arcs centered on the support. When both error terms vanish, it identifies uniform angular measure; we use this in the next subsection. The proof adapts the comparison of intervals at an endpoint of a gap in Kirchheim and Preiss~\cite[proof of Proposition~2.1]{KP}.

\begin{lemma}\label{lem:angular-gap}
Let $\lambda$ be a probability measure on $\T$ with support $E$.
Set
\[
 \alpha(\lambda)=\sup_{\theta\in\T}\lambda(\{\theta\}),
 \qquad
 \delta=\sup_{\theta,\phi\in E,\ 0\le t\le \frac{\pi}{2}}
    |\lambda(I(\theta,t))-\lambda(I(\phi,t))|.
\]
Then $\Darc(\lambda)\le C(\delta+\alpha(\lambda))$
for an absolute constant $C$.
\end{lemma}

\begin{proof}
For $0\le t\le\frac{\pi}{2}$, Fubini's theorem gives the average arc mass:
\[
 \frac{1}{2\pi}\int_{\T}\lambda(I(\theta,t))\,d\theta
   =\int_{\T}\frac{|I(\phi,t)|}{2\pi}\,d\lambda(\phi)=\frac{t}{\pi}.
\]
It therefore suffices to bound the oscillation of $\lambda(I(\theta,t))$ over all $\theta\in\T$ by $C(\alpha(\lambda)+\delta)$. Indeed, the mass of each closed arc of length $2t$ differs from the average $\frac{t}{\pi}$ by at most this oscillation. Deleting one endpoint costs at most $\alpha(\lambda)$, and a longer half-open arc has the same absolute discrepancy as its complement. The empty arc and the full circle have zero discrepancy. If $E=\T$, the oscillation is at most $\delta$ by hypothesis. If $E$ is a singleton, the conclusion follows from $\alpha(\lambda)=1$.

Suppose that $E\ne\T$ and that $E$ contains at least two points. The components of $\T\setminus E$ have total length at most $2\pi$, so one has greatest length, say $g$. Every point of $\T$ is within angular distance $\frac{g}{2}$ of $E$. To extend the comparison to arbitrary centers, we first bound the mass of arcs of length at most $g$.

Choose coordinates in which the longest gap is $(-g,0)$. All intervals below are understood modulo $2\pi$. We claim that
\begin{equation}\label{eq:angular-dyadic}
 \lambda([s,2s])\le \alpha(\lambda)+\delta
 \qquad\left(0<s\le\frac{g}{8}\right).
\end{equation}
If $[s,2s]$ meets $E$, let $u$ be its first support point. Since $u\le\frac{g}{4}<\frac{\pi}{2}$ and $[-u,0)$ lies in the gap, comparison at the centers $u,0\in E$ gives
\[
 \lambda((u,2u])=\lambda(I(u,u))-\lambda(I(0,u))\le\delta.
\]
Since $E\cap[s,2s]\subset[u,2u]$, adding $\lambda(\{u\})\le\alpha(\lambda)$ proves \eqref{eq:angular-dyadic}. An interval disjoint from $E$ has zero mass.

Let $s_*=\max(E\cap[0,\frac{g}{8}])$. Then
\[
 \lambda\left(I\left(0,\frac{g}{8}\right)\right)=\lambda([0,s_*]).
\]
If $s_*=0$, this mass is at most $\alpha(\lambda)$. If $s_*>0$, apply \eqref{eq:angular-dyadic} to $[\frac{s_*}{2},s_*]$ and $[s_*,2s_*]$. These intervals cover $I(s_*,\frac{s_*}{2})=[\frac{s_*}{2},\frac{3s_*}{2}]$, so comparison at the centers $0$ and $s_*$ gives
\[
 \lambda\left(\left[0,\frac{s_*}{2}\right]\right)
 =\lambda\left(I\left(0,\frac{s_*}{2}\right)\right)
 \le\delta+\lambda\left(I\left(s_*,\frac{s_*}{2}\right)\right)
 \le2\alpha(\lambda)+3\delta.
\]
Adding the bound for $[\frac{s_*}{2},s_*]$ yields
\[
 \lambda\left(I\left(0,\frac{g}{8}\right)\right)
 \le3\alpha(\lambda)+4\delta
\]
in both cases. Comparing arcs of the same radius at other support points, we obtain
\[
 \lambda\left(I\left(\phi,\frac{g}{8}\right)\right)
 \le3\alpha(\lambda)+5\delta
 \qquad(\phi\in E).
\]

Every arc of length at most $g$ can be covered by eight arcs of length at most $\frac{g}{8}$. Any such smaller arc that meets $E$ is contained in $I(\phi,\frac{g}{8})$ for a point $\phi\in E$ in the arc. If it does not meet $E$, it has zero mass. Thus, every arc of length at most $g$ has mass at most
\[
 8\bigl(3\alpha(\lambda)+5\delta\bigr).
\]

Fix $\theta\in\T$ and choose $\phi\in E$ within angular distance $\frac{g}{2}$ of $\theta$. By the triangle inequality, the symmetric difference of $I(\theta,t)$ and $I(\phi,t)$ is contained in
\[
 I\left(\theta-t,\frac{g}{2}\right)
 \cup I\left(\theta+t,\frac{g}{2}\right).
\]
Indeed, each point in the symmetric difference has angular distance from $\theta$ within $\frac{g}{2}$ of $t$. The inclusion remains valid when the arcs overlap or cross $0$. Each arc in the union has length $g$, so the preceding estimate gives
\[
 \bigl|\lambda(I(\theta,t))
       -\lambda(I(\phi,t))\bigr|
 \le16\bigl(3\alpha(\lambda)+5\delta\bigr).
\]

Finally, for arbitrary centers $\theta,\theta'\in\T$, choose nearby points $\phi,\phi'\in E$. Apply the last estimate at both centers and use
\[
 \bigl|\lambda(I(\phi,t))
       -\lambda(I(\phi',t))\bigr|\le\delta.
\]
This gives the required oscillation bound and completes the proof.
\end{proof}

\subsection{Convergence to the circle and exclusion of finite limits}

The preceding angular comparison identifies the limiting measure as normalized arclength when its support is infinite. To rule out a finite limit, we apply
Lemma~\ref{lem:width} at two successive scales.

\begin{lemma}\label{lem:qual}
Let $\mu_j$ be compactly supported planar probability measures with barycenter
zero and support $S_j$ of diameter one. If
$\eps(\mu_j)\to0$ and $\alpha(\mu_j)\to0$, then
\[
 \HH(S_j,C_{\frac{1}{2}})\to0
 \qquad\text{and}\qquad
 \mu_j\rightharpoonup\sig .
\]
\end{lemma}

\begin{proof}
We first consider the possible subsequential limits.
Write $\eps_j=\eps(\mu_j)$. All supports lie in the closed unit disk.
Hausdorff compactness of the nonempty compact subsets of this disk
and weak compactness of probability measures give, from any subsequence,
a further subsequence for which $S_j\to K$ and $\mu_j\rightharpoonup\nu$. The set $K$ has
diameter one, $\nu$ has barycenter zero, and $\supp\nu\subset K$.

For $p,q\in K$, choose $p_j,q_j\in S_j$ tending to $p,q$. The two
squared-distance distributions at $p_j,q_j$ are supported on $[0,1]$, and their
distribution functions differ by at most $\eps_j$. For
$f\in C^1([0,4])$, integration by parts therefore gives
\[
 \left|\int \bigl(f(|p_j-z|^2)-f(|q_j-z|^2)\bigr)\,d\mu_j(z)\right|
 \le \eps_j\int_0^1|f'(t)|\,dt .
\]

As $p_j\to p$ and $q_j\to q$, the functions
$f(|p_j-z|^2)$ and $f(|q_j-z|^2)$ converge uniformly in $z$
on the unit disk. Passing to the limit by weak convergence gives
\[
 \int f(|p-z|^2)\,d\nu(z)
 =
 \int f(|q-z|^2)\,d\nu(z)
 \qquad (f\in C^1([0,4])).
\]
Uniform approximation by $C^1$ functions extends this identity to
all continuous $f$ on $[0,4]$. Hence, the squared-distance distribution
under $\nu$ is independent of the center in $K$.

If $p\in\supp\nu$, then, for every $r>0$,
\[
 \nu\bigl(\{z:|p-z|^2\le r^2\}\bigr)
 =\nu(\ball(p,r))>0
\]
by the definition of the support. Since the squared-distance
distribution is the same at every point of $K$, every such point
belongs to $\supp\nu$. Thus, $K=\supp\nu$. The identity
$\int|p-z|^2\,d\nu(z)=|p|^2+\int|z|^2\,d\nu(z)$ shows that $|p|$ is
constant on $K$. This constant is positive since $\diam K=1$.
Write $K\subset C_{r_*}$ with $r_*>0$. If $K$ is infinite, the common
squared-distance distribution assigns mass $\nu(\{p\})$ to $\{0\}$
at every $p\in K$. Hence, $\nu(\{p\})$ is constant over $p\in K$. This constant must vanish, since $\nu$ is a probability measure.
Let $\lambda=(\arg)_\#\nu$. The angular map is a homeomorphism from $C_{r_*}$ to $\T$, so $\supp\lambda=\arg K$ and $\alpha(\lambda)=0$. For $p\in K$ and $0\le t\le\frac{\pi}{2}$,
\[
 \lambda(I(\arg p,t))
   =\nu\bigl(\ball(p,2r_*\sin(t/2))\bigr).
\]
The right side is independent of $p$ by equality of the distance distributions.
Lemma~\ref{lem:angular-gap} therefore applies with $\delta=0$ and gives
$\Darc(\lambda)=0$. Thus, $\lambda$ is uniform angular measure and
$\nu=\sigma_{r_*}$. Its support is $C_{r_*}$, and $\diam K=1$ forces $r_*=\frac{1}{2}$.
Hence, $(K,\nu)=(C_{\frac{1}{2}},\sig)$.

Suppose that $K$ is finite. We will show that, after rescaling the
points near each $a\in K$, their limit consists of two points on the
line $a^\perp$. A second rescaling will then produce a set of diameter
one whose widths in two perpendicular directions tend to zero.

The masses of the points of $K$ under $\nu$ all equal $\frac{1}{|K|}$, since the common squared-distance distribution assigns
the mass $\nu(\{a\})$ to $\{0\}$ at every $a\in K$. Since $\diam K=1$, there are at least two points.
Fix a positive radius smaller than one third of the minimum separation of
the points of $K$. For each $a\in K$, let $X_{a,j}$ be the intersection
of $S_j$ with the closed disk of this radius centered at $a$. For large
$j$, these sets partition $S_j$. Each $X_{a,j}$ shrinks to $a$, and
$\mu_j(X_{a,j})\to \frac{1}{|K|}$ because the boundary of the disk has zero
$\nu$-mass. Thus, $u_j=\max_{a\in K}\diam X_{a,j}\to0$ and distinct
members remain a positive distance apart. Also, $u_j>0$ for all sufficiently large $j$,
since a singleton of mass $\mu_j(X_{a,j})$ would contradict
$\alpha(\mu_j)\to0$.
Take $X=X_{a,j}$, $U=S_j$, $s=1$, and $w=u_j$ in
\eqref{eq:qual-width}. Since $c_{S_j}=0$, averaging over $p'$ in
$X_{a,j}$ with its conditional measure gives
\[
 \sup_{p\in X_{a,j}}
 \left|\frac{p-c_{X_{a,j}}}{u_j}\cdot c_{X_{a,j}}\right|
 \le C\eps_j .
\]
Here and throughout the argument excluding finite limits, $C$ may depend on the
fixed set $K$, but is independent of $j$. The vectors $(p-c_{X_{a,j}})/u_j$ have norm at most one, and
$c_{X_{a,j}}\to a$. Hence, every limit of these vectors belongs to
$a^\perp$.

Passing to a common subsequence for the finitely many $a\in K$,
we may assume that the rescaled sets
$\frac{X_{a,j}-c_{X_{a,j}}}{u_j}$ converge in Hausdorff distance
to compact sets $K_a$. The corresponding conditional
measures, after the same rescaling, converge weakly to probability
measures $\eta_a$ with barycenter zero.

We now show that each $K_a$ consists of exactly two
antipodal points lying on the line $a^\perp$.
For $0\le r\le1$,
a disk of radius $ru_j$ about a point of $X_{a,j}$ meets $S_j$ only
in $X_{a,j}$. Since $\mu_j(X_{a,j})^{-1}=|K|+o(1)$ uniformly over
the finite set $K$, its conditional mass at a center $p\in X_{a,j}$ is
\[
 \frac{\mu_j(\ball(p,ru_j))}{\mu_j(X_{a,j})}
   =|K|\,\mu_j(\ball(p,ru_j))+o(1).
\]
For any two centers, even in different clusters, these conditional
masses therefore differ by at most $|K|\eps_j+o(1)$, uniformly in
$r$. For $r>1$, both rescaled disk masses are one. Passing to the
limit against continuous test functions, as at the start of the proof,
therefore gives the same squared-distance distribution at all centers
in all the sets $K_a$. The argument used above to identify the limiting support also gives
$K_a=\supp\eta_a$ for every $a\in K$. By the definition of $u_j$
and the finiteness of $K$, at least one $K_a$ has diameter one.
At an endpoint of such a diameter the squared-distance distribution has $1$ in
its support, because the opposite endpoint belongs to $\supp\eta_a$.
Thus, the common distribution forces every $K_a$ to have diameter one.
For each $a$, the measure $\eta_a$ has barycenter zero, and the mean
squared distance is independent of the center in $K_a$. The second-moment
identity therefore places $K_a$ on a circle centered at zero, whose
radius may at this stage depend on $a$. Since $a\ne0$ and
$K_a\subset a^\perp$, this circle meets the line in at most two points.
The diameter condition forces both points to belong to $K_a$; they are
antipodal and have norm $\frac{1}{2}$. The zero barycenter then gives
each point mass $\frac{1}{2}$ under $\eta_a$.

We now examine the clusters near these two points at a smaller scale.
For every $a$, split $X_{a,j}$ using the closed disks of radius $\frac{1}{4}$
about these two points in the rescaled coordinates. The disks are
disjoint and their boundaries have zero $\eta_a$-mass. The resulting
sets cover $S_j$ for large $j$, and their masses tend to $\frac{1}{2|K|}$.
Their maximum diameter $w_j$ satisfies $w_j=o(u_j)$ by Hausdorff
convergence at scale $u_j$. Moreover, $w_j>0$ for all sufficiently large
$j$, since every cluster has mass tending to $\frac{1}{2|K|}$, whereas
$\alpha(\mu_j)\to0$. The two sets within $X_{a,j}$ are separated by
$(1+o(1))u_j$, and sets belonging to different $X_{a,j}$ remain a
positive distance apart. Thus, the new partition satisfies the separation
condition in \eqref{eq:qual-width} with $w=w_j$.

Choose a member $Y_j$ of diameter $w_j$. Since there are only
$2|K|$ choices of $a$ and of a point of $K_a$, pass to a subsequence
for which $Y_j\subset X_{a,j}$ with fixed $a\in K$ and
$(Y_j-c_{X_{a,j}})/u_j$ converges to $\{z\}$ for a fixed $z\in K_a$.
It follows that $c_{Y_j}\to a$ and $(c_{Y_j}-c_{X_{a,j}})/u_j\to z$.
Apply \eqref{eq:qual-width} to $X=Y_j$, first with $U=S_j$ and $s=1$,
then with $U=X_{a,j}$ and $s=u_j$. In the second application
$\diam X_{a,j}\le u_j$ and all points outside $X_{a,j}$ stay a
positive distance away, hence farther than $4u_j$ for large $j$.
The two estimates give, for every $p,p'\in Y_j$,
\[
 |(p-p')\cdot c_{Y_j}|\le C\eps_jw_j,\qquad
 \left|(p-p')\cdot\frac{c_{Y_j}-c_{X_{a,j}}}{u_j}\right|
 \le C\eps_jw_j .
\]
Choose $p,p'\in Y_j$ with $|p-p'|=w_j$. The two direction vectors
in the display converge to the nonzero perpendicular vectors $a$ and
$z$. Dividing by $w_j$ shows that every limit of the unit vectors
$(p-p')/w_j$ must be perpendicular to both, which is impossible in
$\R^2$. This contradiction excludes a finite limiting support.
Since every subsequence admits a further subsequence with limit
$(C_{\frac{1}{2}},\sig)$, the full sequence converges to this pair.
This proves the lemma.
\end{proof}

\subsection{From disk masses to angular discrepancy}

For a normalized planar probability measure $\mu$, we compare disk masses with arc masses under its angular distribution $\lambda=(\arg)_\#\mu$. The error is controlled by the mass of small disks, which we estimate in the next subsection. Take $\eps$ sufficiently small. Lemma~\ref{lem:radial} gives $R,|p|\ge\frac{1}{3}$ on $S$ and
\[
 \bigl||p|-R\bigr|\le\frac{\eps}{|p|+R}\le2\eps.
\]
Thus, $\arg$ is continuous on $S$, and $\supp\lambda=\arg S$ by compactness and the definition of support.

Let $s\in[0,\pi]$ be the angular distance between $p,q\in S$. Their radial projections onto $C_R$ are at distance $\ell(s)=2R\sin(\frac{s}{2})$. Each projection moves its point by at most $2\eps$, so
\[
 \bigl||p-q|-\ell(s)\bigr|\le4\eps.
\]
Fix $0\le t\le\frac{\pi}{2}$. If $q$ lies in the symmetric difference
\[
 \ball(p,\ell(t))\mathbin{\triangle}
 (\arg)^{-1}(I(\arg p,t)),
\]
then $|\ell(s)-\ell(t)|\le4\eps$. Choose $\eps$ small enough that
\[
 4\eps<R(\sqrt3-\sqrt2)
 =\ell\left(\frac{2\pi}{3}\right)-\ell\left(\frac{\pi}{2}\right).
\]
Since $R\ge\frac{1}{3}$, this requires only an absolute upper bound on $\eps$. The function $\ell$ is increasing, so $s<\frac{2\pi}{3}$. Its derivative is at least $\frac{R}{2}$ on $[0,\frac{2\pi}{3}]$. The mean value theorem therefore gives $R|s-t|\le8\eps$.

Hence, the angles at which the disk and the arc can differ lie in the two closed arcs of radius $\frac{8\eps}{R}$ about $\arg p-t$ and $\arg p+t$. If $q_0\in S$ projects into one of these arcs, every $q\in S$ projecting into the same arc satisfies
\[
 |q-q_0|\le4\eps+R\,\frac{16\eps}{R}=20\eps.
\]
The first term accounts for the two radial displacements, and the second bounds the chord between the projections. Thus, each endpoint arc has $\lambda$-mass at most $Q(20\eps)$. Points of $S$ with the same angle have the same radial projection and are therefore within $4\eps$ of one another. Their total mass is also at most $Q(20\eps)$. When $\eps=0$, the disk and the arc select the same points of $S$, and each ray from the origin meets $S$ in at most one point.

It follows that, for each $p\in S$, the mass of $I(\arg p,t)$ under $\lambda$ differs from $\mu(\ball(p,\ell(t)))$ by at most $2Q(20\eps)$. The disks associated with any two support points have the same radius $\ell(t)$, so their masses differ by at most $\eps$. Hence, the quantities in Lemma~\ref{lem:angular-gap} satisfy
\[
 \delta\le\eps+4Q(20\eps),
 \qquad \alpha(\lambda)\le Q(20\eps).
\]
Applying that lemma to control the discrepancy on all arcs gives
\begin{equation}\label{eq:arc-before-concentration}
 \Darc(\lambda)\le C\bigl(\eps+Q(20\eps)\bigr).
\end{equation}

\subsection{Mass in small disks and the transport estimate}

To complete the estimate in \eqref{eq:arc-before-concentration},
we need to bound $Q(20\eps)$ in terms of $\eps$ and $\alpha$.
The following lemma gives the required bound.

\begin{lemma}\label{lem:small-disk}
For every normalized probability measure $\mu$ on $\R^2$,
one has $Q(20\eps)\le C(\eps+\alpha)$ for an absolute constant $C$.
\end{lemma}

\begin{proof}
When $\eps=0$, we have $Q(20\eps)=Q(0)=\alpha$. Suppose, for a
contradiction, that the estimate fails. Then there is a sequence of
normalized probability measures with $\eps>0$ such that
\[
       \beta=Q(20\eps)>0,\qquad \frac{\eps+\alpha}{\beta}\longrightarrow 0.
\]
We omit the sequence indices. We will find a subset $X\subset S$,
separated from the rest of $S$, with diameter $u>0$. Applying
Lemma~\ref{lem:qual} to its conditional measure will give width at least
$u/2$ in every direction. We will then use \eqref{eq:shell} with a
second set $T$ to show that the width in the direction of $c_X-c_T$
is $o(u)$.

Since $\beta\le1$, we have $\eps,\alpha\to0$, so
Lemma~\ref{lem:qual} gives $\mu\rightharpoonup\sig$. We first show
that $\beta\to0$.
Indeed, otherwise a subsequence has disks of radii $20\eps\to0$
and mass at least some $m_*>0$. Their centers lie in $\ball(0,1)$, so
we can pass to a further subsequence along which the centers converge to
some $z$. For each $r>0$, the closed disk $\ball(z,r)$ eventually
contains all these disks. The closed-set inequality for weak convergence
gives $\sig(\ball(z,r))\ge m_*$. Letting $r\downarrow0$, we obtain
$\sig(\{z\})\ge m_*$, contrary to the fact that $\sig$ has no atoms.

Since $\eps=o(\beta)$, \eqref{eq:arc-before-concentration} gives
$\Darc(\lambda)=O(\beta)$. In particular,
\begin{equation}\label{eq:arc-local-mass}
        \lambda(I)\le C(|I|+\beta)
\end{equation}
for every half-open arc $I$. The same bound holds for closed arcs:
enlarge each such arc to half-open arcs whose lengths tend to $|I|$.

Let $\tau$ be the least radius of a disk centered on $S$ with mass at
least $\frac{\beta}{2}$, and let $x\in S$ be a center attaining this minimum.
To justify this choice, observe that the admissible pairs in
$S\times[0,20\eps]$ form a nonempty compact set. Indeed, if admissible
pairs $(x_i,r_i)$ converge to $(y,r)$, then
$\ball(x_i,r_i)\subset\ball(y,r+\eta)$ eventually for each $\eta>0$.
Hence, $\mu(\ball(y,r+\eta))\ge\frac{\beta}{2}$. Letting $\eta\downarrow0$
shows that $(y,r)$ is also admissible.
Since $\alpha< \frac{\beta}{2}$ eventually, we have
\[
  0<\tau\le 20\eps=o(\beta),\qquad
  \mu(\ball(p,\tau))\ge \frac{\beta}{2}-\eps\ge \frac{\beta}{3}\quad (p\in S)
\]
for all sufficiently large indices, where the second bound follows by
comparing disk masses at radius $\tau$. Moreover,
$S\cap\ball(x,\tau)$ has diameter at least $\tau$. Otherwise, a disk
centered at any point of this set, with radius equal to its diameter,
would have mass at least $\frac{\beta}{2}$ and contradict the minimality of $\tau$.

We next establish a packing bound. Fix $H>0$. At most $N_H$ pairwise
disjoint disks $\ball(p,\tau)$ can have centers in $S$ whose angles
belong to an arc of length $H\beta$, where $N_H$ depends only on $H$. By Lemma~\ref{lem:radial},
$|p|\ge c>0$ on $S$ for an absolute $c$ and all large indices. For
$p,q\in S$ at angular distance $s\in[0,\pi]$,
\[
 |p-q|^2=(|p|-|q|)^2+4|p||q|\sin^2 \big(\frac{s}{2}\big)
       \ge \frac{4c^2s^2}{\pi^2}.
\]
Thus, the intersections of these disks with $S$ project into an arc
of length at most $H\beta+\frac{\pi \tau}{c}$. By \eqref{eq:arc-local-mass}, their total
mass is at most $C(H+1)\beta$, since $\tau\le\beta$ eventually. Each
disk has mass at least $\frac{\beta}{3}$, so we can take
$N_H=\lceil3C(H+1)\rceil$.

To obtain a separated subset, consider the $N_1+1$ closed annuli
centered at $x$ with radial intervals
$[\Lambda\tau,4\Lambda\tau]$, where $\Lambda=2\cdot8^i$ and
$0\le i\le N_1$. Every point of $S$ in these annuli lies within
$8^{N_1+1}\tau=o(\beta)$ of $x$. Thus, their angles belong to a single
arc of length $\beta$ for all sufficiently large indices. Points chosen from different annuli
are more than $2\tau$ apart. If every annulus met $S$, the corresponding
$\tau$-disks would violate the bound $N_1$. Choose an annulus disjoint
from $S$ and set
\[
  X=S\cap\ball(x,\Lambda\tau),\qquad u=\diam X .
\]
The choice of $\tau$ and the empty annulus give
\[
     \mu(X)\ge \frac{\beta}{2},\qquad \tau\le u\le 2\Lambda\tau,\qquad
     \dist(X,S\setminus X)\ge3\Lambda\tau>u .
\]
Thus, $X$ is both closed and open relative to $S$, and its conditional
measure has support $X$. By Lemma~\ref{lem:shell}, this measure has
discrepancy at most $\frac{2\eps}{\beta}$ and largest singleton mass
at most $\frac{2\alpha}{\beta}$. Both quantities tend to zero. The similarity $p\mapsto \frac{p-c_X}{u}$
normalizes the conditional measure and preserves both bounds.
By Lemma~\ref{lem:qual}, $\frac{X-c_X}{u}$ converges to $C_{\frac{1}{2}}$ in Hausdorff
distance. For each unit vector $e$, the rescaled set therefore has points
within $\frac{1}{4}$ of $\frac{e}{2}$ and $-\frac{e}{2}$, uniformly in $e$ for all large indices.
Their projections onto $e$ differ by at least $\frac{1}{2}$. Scaling back gives
\begin{equation}\label{eq:quant-width}
      \inf_{|e|=1}\ \sup_{p,p'\in X}|(p-p')\cdot e|\ge \frac{u}{2}.
\end{equation}

We now construct a set $T$ of mass at least $\frac{\beta}{3}$ and an
interval of length $O(\tau)$ that selects $T$ by squared distance from
every $p\in X$. This will allow us to apply Lemma~\ref{lem:shell}
with the same set $T$ at every center in $X$. Take a maximal set $Z\subset S$ whose points
are pairwise more than $2\tau$ apart. Such a set is finite by compactness.
The disks $\ball(z,\tau)$, $z\in Z$, are disjoint, and the disks
$\ball(z,2\tau)$ cover $S$ by maximality. Assign each point of $S$
to a nearest center in $Z$, fixing any ordering of $Z$ to break ties.
The set $V_z$ of points assigned to $z$ is Borel and satisfies
\[
  S\cap\ball(z,\tau)\subset V_z\subset\ball(z,2\tau),
  \qquad \mu(V_z)\ge \frac{\beta}{3} .
\]

Let $s_z\in[0,\pi]$ be the angular distance between $x$ and $z$.
There is a center $z_*\in Z$ with $\frac{\pi}{3}\le s_{z_*}\le\frac{2\pi}{3}$.
Indeed, the arc from $\arg x+\frac{5\pi}{12}$ to $\arg x+\frac{7\pi}{12}$ has mass
at least $\frac{1}{12}-\Darc(\lambda)>0$ eventually. A support point with
angle in this arc lies within $2\tau$ of its assigned center.
The preceding angle estimate bounds the angular displacement by
$O(\tau)$, giving the required range for its center.

For $z\in Z$, let $d_z=|x-z|^2$. If $p\in X$ and $q\in V_z$,
the diameter of $S$ is one, so
\[
 \bigl||p-q|^2-d_z\bigr|
 \le (|p-q|+|x-z|)(|p-x|+|q-z|)
 \le 2(\Lambda+2)\tau .
\]
Set $\kappa=2(2\cdot8^{N_1}+2)$ and
$J_z=[d_z-\kappa\tau,d_z+\kappa\tau]$. All squared distances
from $X$ to $V_z$ belong to $J_z$, since $\Lambda\le2\cdot8^{N_1}$.

To control the intervals near $d_{z_*}$, we bound the number of
centers $z\in Z$ with $|d_z-d_{z_*}|\le\beta$.
Lemma~\ref{lem:radial} and the cosine rule give, uniformly in $z$,
\[
 d_z=2R^2(1-\cos s_z)+O(\eps).
\]
For these centers, this yields
$|\cos s_z-\cos s_{z_*}|\le C(\beta+\eps)$, since $R$ is bounded
below. As $s_{z_*}\in[\frac{\pi}{3},\frac{2\pi}{3}]$, all such $s_z$ lie in
$\big[\frac{\pi}{4}, \frac{3\pi}{4} \big]$ eventually. On this interval, sine is bounded
below, so the mean value theorem gives $|s_z-s_{z_*}|\le C\beta$.
Thus, these centers project into two arcs of length $H\beta$
for an absolute $H$. Their $\tau$-disks are disjoint, so there are
at most $2N_H$ such centers.

Let $J_*$ be the connected component containing $d_{z_*}$ in the
union of the intervals $J_z$ with $|d_z-d_{z_*}|\le\beta$. It is a closed interval
of length at most $4\kappa N_H\tau$, the sum of the lengths of at most
$2N_H$ intervals. Every excluded interval has distance at least
$\beta-\kappa\tau$ from $d_{z_*}$. This exceeds $4\kappa N_H\tau$
eventually because $\tau=o(\beta)$. Hence, $J_*$ is also a component
of the full union $\bigcup_{z\in Z}J_z$. Set
\[
  T=\bigcup_{J_z\subset J_*}V_z .
\]
For $p\in X$ and $q\in V_z$, we have $|p-q|^2\in J_z$.
Since $J_z$ is either contained in $J_*$ or disjoint from it, this proves
\[
 \{q\in S:|p-q|^2\in J_*\}=T\quad(p\in X),\qquad
 |J_*|\le 4\kappa N_H\tau,\qquad \mu(T)\ge\mu(V_{z_*})\ge \frac{\beta}{3}.
\]

It remains to estimate the width of $X$ in the direction of $c_X-c_T$.
We first show that $|c_X-c_T|$ is bounded below by an absolute positive
constant. The cosine rule above and
$s_{z_*}\ge \frac{\pi}{3}$ give $d_{z_*}\ge a$ for some absolute $a>0$ and
all large indices. For each $q\in T$, the numbers $d_{z_*}$ and $|x-q|^2$
both lie in $J_*$, so $|x-q|^2\ge \frac{a}{2}$ eventually. Lemma~\ref{lem:radial}
also gives $\bigl||x|^2-|q|^2\bigr|\le2\eps$. Consequently,
\[
  x\cdot(x-q)=\tfrac12\bigl(|x-q|^2+|x|^2-|q|^2\bigr)\ge \frac{a}{8}.
\]
Average this inequality over $T$. Since $|x|\le1$ and
$|c_X-x|\le\Lambda\tau\to0$, it follows that
\[
 |c_X-c_T|\ge x\cdot(c_X-c_T)
       \ge x\cdot(x-c_T)-\Lambda\tau\ge a/16
\]
for large indices.

For every $p\in X$, the separation $\dist(X,S\setminus X)>u$ implies
that $[0,u^2]$ selects exactly $X$ by squared distance from $p$, while
$J_*$ selects exactly $T$. Apply \eqref{eq:shell} to both intervals. For $p,p'\in X$, subtracting the corresponding expressions gives
\[
 (|p-c_T|^2-|p'-c_T|^2)-(|p-c_X|^2-|p'-c_X|^2)
       =2(p-p')\cdot(c_X-c_T).
\]
Thus,
\[
  2\sup_{p,p'\in X}|(p-p')\cdot(c_X-c_T)|
   \le \frac{2\eps |J_*|}{\mu(T)}+\frac{2\eps u^2}{\mu(X)}
   \le C\frac{\eps}{\beta}(\tau+u^2).
\]
Divide by $2u|c_X-c_T|$ and take $e=(c_X-c_T)/|c_X-c_T|$.
Since $\tau\le u\le 2\Lambda\tau\to0$, we obtain
\[
  \frac{1}{u}\sup_{p,p'\in X}|(p-p')\cdot e|
       \le C\frac{\eps}{\beta}\left(\frac{\tau}{u}+u\right)\longrightarrow0.
\]
This contradicts \eqref{eq:quant-width} and proves the small-disk estimate.
\end{proof}

\subsection{Proof of Theorem~\ref{thm:main}}
Normalize $\mu$ to have barycenter zero and support of diameter one.
Choose an absolute $\eps_0>0$ small enough that Lemma~\ref{lem:radial}
and \eqref{eq:arc-before-concentration} apply for $\eps<\eps_0$.

We first consider the case $\eps\ge\eps_0$.
Since the barycenter is zero and the diameter of $S$ is one,
we have $S\subset\ball(0,1)$. Thus,
$|p-q|\le3/2$ for $p\in S$ and $q\in C_{\frac{1}{2}}$.
The product coupling $\mu\otimes\sig$ therefore gives
\[
 W_\infty(\mu,\sig)\le\frac32
 \le\frac{3\eps}{2\eps_0}.
\]
Hence, the required estimate holds in this case after adjusting the
absolute constant.

Now assume $\eps<\eps_0$ and set $\lambda=(\arg)_\#\mu$.
By Lemma~\ref{lem:small-disk},
$Q(20\eps)\le C(\eps+\alpha)$, so
\eqref{eq:arc-before-concentration} becomes
\begin{equation}\label{eq:quant-final-arc}
 \Darc(\lambda)\le C(\eps+\alpha).
\end{equation}
Radial projection onto $C_R$ moves each point of $S$
by at most $C\eps$, by Lemma~\ref{lem:radial}.
The projected measure has angular distribution $\lambda$.
By Lemma~\ref{lem:quantile}, it can be coupled to
$\sigma_R$ with angular displacement at most
$2\pi\Darc(\lambda)$.
A chord on $C_R$ is at most $R$ times its angular
length. Since $R\le1$, the triangle inequality and
\eqref{eq:quant-final-arc} give
\[
 W_\infty(\mu,\sigma_R)
 \le C\eps+2\pi R\Darc(\lambda)
 \le C(\eps+\alpha).
\]
It remains to replace $C_R$ by $C_{\frac{1}{2}}$.
The supports of $\mu$ and $\sigma_R$ have diameters $1$ and $2R$,
respectively. Their diameter difference is at most
twice $W_\infty(\mu,\sigma_R)$ by
\eqref{eq:support-transport}, so
\[
 |1-2R|\le 2W_\infty(\mu,\sigma_R),
 \qquad
 |R-\frac{1}{2}|\le W_\infty(\mu,\sigma_R).
\]
Radial transport from $C_R$ to $C_{\frac{1}{2}}$ sends
$\sigma_R$ to $\sig$ at cost $|R-\frac{1}{2}|$.
It follows that
\[
 W_\infty(\mu,\sig)
 \le 2W_\infty(\mu,\sigma_R)
 \le C(\eps+\alpha).
\]

Finally, the inverse similarity $p\mapsto b+Lp$ takes $\sig$
to $(x\mapsto b+x)_\#\sigma_{\frac{L}{2}}$ and multiplies
all displacements by $L$.
This proves \eqref{eq:main}.
\section{Proofs of Corollaries~\ref{cor:measures} and~\ref{cor:polygon}}
\label{sec:corollaries}

\begin{proof}[Proof of Corollary~\ref{cor:measures}]
For a normalized probability measure $\mu$ with support $S$, disks of radius zero give
\[
 \alpha(\mu)\le\eps(\mu)+\inf_{p\in S}\mu(\{p\})
             \le\eps(\mu)+|S|^{-1}.
\]
Indeed, among any $m$ distinct support points, at least one has mass at
most $\frac{1}{m}$. Take $m=|S|$ if $S$ is finite and let $m\to\infty$ otherwise.
Substitution in Theorem~\ref{thm:main} gives
$W_\infty(\mu,\sig)\le C(\eps(\mu)+|S|^{-1})$, proving
$\mathrm{(i)}\Rightarrow\mathrm{(ii)}$ when $|S_j|\to\infty$.

If $\mathrm{(ii)}$ holds, then
$\HH(S_j,C_{\frac{1}{2}})\le W_\infty(\mu_j,\sig)\to0$.
Choose couplings of $\mu_j$ and $\sig$ with displacements at most
$W_\infty(\mu_j,\sig)+\frac{1}{j}$ almost surely. Both coordinates lie in
$\ball(0,1)$. Uniform continuity on this disk shows that the integrals
of any continuous test function against the two marginals differ by a
quantity tending to zero. Hence, $\mu_j\rightharpoonup\sig$, proving $\mathrm{(iii)}$.

Suppose that $\mathrm{(iii)}$ holds and $\mathrm{(i)}$ fails. Along a subsequence, there
are centers $p_j,q_j\in S_j$ and radii $r_j$ such that
\[
 \liminf_{j\to\infty}
 \bigl|\mu_j(\ball(p_j,r_j))-\mu_j(\ball(q_j,r_j))\bigr|>0.
\]
The centers lie in $\ball(0,1)$, so a further
subsequence gives $p_j\to p$ and $q_j\to q$. Hausdorff convergence gives
$p,q\in C_{\frac{1}{2}}$. By Subsection~\ref{sec:prelim}, the corresponding
squared-distance distributions converge weakly to those from $p$ and $q$
under $\sig$. These two limiting distributions agree, since a rotation
taking $p$ to $q$ preserves $\sig$.

For each $t\ge0$, the set
\[
 \{z\in C_{\frac{1}{2}}:|p-z|^2=t\}
\]
contains at most two points, each of zero $\sig$-mass.
Thus, the common limiting distribution has no atoms, and its distribution
function is continuous. By Subsection~\ref{sec:prelim}, the distribution
functions corresponding to $p_j$ and $q_j$ converge uniformly to this
same function. Evaluating their difference at $r_j^2$ gives
\[
 \bigl|
 \mu_j(\ball(p_j,r_j))
 -\mu_j(\ball(q_j,r_j))
 \bigr|\longrightarrow0,
\]
contradicting the choice of the disks. This proves
$\mathrm{(iii)}\Rightarrow\mathrm{(i)}$ and completes the proof.
\end{proof}

\begin{proof}[Proof of Corollary~\ref{cor:polygon}]
We first apply the similarity $x\mapsto(x-b)/L$, which preserves disk
counts and cyclic order about the centroid and divides all displacements
by $L$. The uniform probability measure $\mu_P$ on the normalized set satisfies
\[
 \alpha(\mu_P)=\frac{1}{n},
 \qquad
 \eps(\mu_P)\le\frac{k}{n}.
\]

Suppose first that $\frac{k}{n}$ is below the absolute threshold used in
\eqref{eq:quant-final-arc}. By Lemma~\ref{lem:radial}, every point of $P$
has positive distance from the origin, so its angle is well-defined.
Moreover, \eqref{eq:quant-final-arc} gives
\[
 \Darc((\arg)_\#\mu_P)\le C\frac{k+1}{n}.
\]
Choose a direction outside $\arg P$ and cut the circle of angles there.
Order the points $p_j$ by their angles $\theta_j$ measured from this cut,
breaking ties arbitrarily. Since each point has mass $\frac{1}{n}$,
the fraction of angles strictly below $\theta_j$ is at most
$\frac{j-1}{n}$, while the fraction at or below $\theta_j$ is at least
$\frac{j}{n}$. Thus, $\theta_j$ is the $\frac{j-\frac{1}{2}}{n}$ quantile,
even when several points have the same angle.

Set $\phi_j=\frac{2\pi(j-\frac{1}{2})}{n}$. The quantile estimate in
Lemma~\ref{lem:quantile} gives
\[
 |\theta_j-\phi_j|
 \le 2\pi\Darc((\arg)_\#\mu_P)
 \le C\,\frac{k+1}{n}.
\]
Let $v_j\in C_{\frac{1}{2}}$ have angle $\phi_j$ from the same cut.
These points are consecutive vertices of a regular $n$-gon.
By Theorem~\ref{thm:main} and \eqref{eq:support-transport},
\[
 \max_{p\in P}\left||p|-\frac{1}{2}\right|
 \le\HH(P,C_{\frac{1}{2}})
 \le W_\infty(\mu_P,\sig)
 \le C\,\frac{k+1}{n}.
\]
Projecting $p_j$ radially onto $C_{\frac{1}{2}}$ and then following the
circle to $v_j$, we obtain
\[
 |p_j-v_j|
 \le \left||p_j|-\frac{1}{2}\right|
       +\frac{1}{2}|\theta_j-\phi_j|
 \le C\,\frac{k+1}{n}.
\]
The matching preserves cyclic order by construction.

If $\frac{k}{n}$ is at least the threshold, then $\frac{k+1}{n}$ is
bounded below by an absolute positive constant. Since
$P\subset\ball(0,1)$, every matching to a regular $n$-gon on
$C_{\frac{1}{2}}$ has displacement at most $\frac{3}{2}$, which is at most
$C\frac{k+1}{n}$ after adjusting the constant. When $0\notin P$,
we may again match the points and vertices in cyclic order.

Finally, the inverse similarity $x\mapsto b+Lx$ centers the polygon at
$b$, gives it circumradius $\frac{L}{2}$, and multiplies all displacements
by $L$. This proves \eqref{eq:matching}.
\end{proof}

\section{Proof of Proposition~\ref{prop:nonhomogeneous-plane}}\label{sec:homogeneity}

We prove Proposition~\ref{prop:nonhomogeneous-plane} using a periodic
subset of the square lattice. The proof compares the numbers of lattice
points in different residue classes inside disks of arbitrary radius.
A nonhomogeneous uniformly distributed measure in the plane must have
unbounded support and infinite mass. Indeed, Kirchheim and Preiss proved
that every uniformly distributed measure with bounded planar support is
homogeneous~\cite[Proposition~2.4 and Remark~2.5]{KP}. From an unbounded
support, one can choose infinitely many centers whose pairwise distances
are greater than two. The closed unit disks about these centers are
pairwise disjoint and have the same positive mass, so the total mass
is infinite.

\begin{proof}[Proof of Proposition~\ref{prop:nonhomogeneous-plane}]
Define $h:\mathbb Z^2\to\mathbb Z/5\mathbb Z$ and $P\subset\mathbb Z^2$ by
\[
 h(i,j)=i+2j\pmod5,
 \qquad P=h^{-1}(\{0,1,2\}).
\]
The set $P$ is invariant under translations by the index-five sublattice
$\ker h$, so it is periodic. Since every bounded disk contains only
finitely many lattice points, the counting measure on $P$ is a Radon
measure with support $P$.
For every $p\in P$ and $0\le r<1$, the disk $B(p,r)$
has mass one. Thus, the counting measure is zero-dimensional
in the sense that its support-centered ball masses are constant
for all sufficiently small radii. This should not be confused
with a $0$-uniform measure, whose ball masses are constant
at every radius.

Fix $r\ge0$. The quarter-turn $(i,j)\mapsto(-j,i)$ preserves
$\ball(0,r)$ and satisfies
\[
 h(-j,i)=2i-j\equiv 2(i+2j)\pmod5.
\]
Multiplication by $2$ cycles through the nonzero residues in the order
$1,2,4,3$. Hence, for every $a\in\{1,2,3,4\}$,
\[
 |\ball(0,r)\cap h^{-1}(a)|=|\ball(0,r)\cap h^{-1}(1)|.
\]
For $p\in P$, additivity of $h$ gives
\[
 P-p=h^{-1}\bigl(\{0,1,2\}-h(p)\bigr).
\]
Since $h(p)\in\{0,1,2\}$, the set of residues on the right consists
of zero and two distinct nonzero residues. Translating the disk gives
\[
 \begin{aligned}
 |P\cap\ball(p,r)|
 &=|(P-p)\cap\ball(0,r)|\\
 &=|\ball(0,r)\cap\ker h|
   +2|\ball(0,r)\cap h^{-1}(1)|.
 \end{aligned}
\]
The last expression is independent of $p$, which proves uniform
distribution for every Euclidean radius.

To prove nonhomogeneity, consider the four unit displacements
$(1,0),(0,1),(-1,0),(0,-1)$, whose residues are $1,2,4,3$,
respectively. At $(0,0)$, only the first two lead to points of $P$,
so the two unit neighbors form a right angle. At $(1,0)$, the
endpoint residues are $2,3,0,4$, so the two unit neighbors lie on
opposite sides of $(1,0)$ on the same line. These are exactly the
nearest neighbors in each case, since distinct lattice points have
distance at least one. Every isometry preserving the counting measure
preserves $P$ and the angle between the two nearest neighbors.
Therefore, no such isometry carries $(0,0)$ to $(1,0)$.
This proves the proposition.
\end{proof}

The point set underlying our construction already appears in
Axenovich's classification of two-colorings of the square
grid~\cite[Section~3, Fig.~2]{Ax}. To see the connection, color the
points of $P$ black and those of $\mathbb Z^2\setminus P$ white.
The four unit neighbors of each lattice point have the four residues
different from its own. Thus, every white point has one white and
three black neighbors, while every black point has two neighbors of
each color. With the colors ordered as white, black, the coloring
matrix is
\[
 \begin{pmatrix}1&3\\2&2\end{pmatrix}.
\]
By \cite[Theorem~7]{Ax}, this matrix determines the coloring up to grid
isomorphism. The classification in \cite[Section~3]{Ax} uses counts
of unit neighbors. Our quarter-turn argument proves that the disk
counts agree at every center in $P$ for every Euclidean radius.
Together with the failure of homogeneity, this answers the planar
existence questions in \cite[Remark~2.5]{KP} and
\cite[Question~2(2)]{LP}.

For the existence question without a restriction on dimension,
\cite[Question~2(1)]{LP}, an earlier finite example follows from the
work of Cohn, Elkies, Kumar, and Sch\"urmann~\cite[Section~3]{CEKS}.
They realize a $12$-regular graph on $25$ vertices as a
\emph{two-distance set} in $\R^{12}$ with trivial symmetry group.
The two distances distinguish adjacent vertices from nonadjacent
ones. Since every vertex has $12$ neighbors and
$25-1-12=12$ nonneighbors, the possible closed-ball counts are
$1$, $13$, and $25$, with the same transition radii at every vertex.
Hence, the counting measure is uniformly distributed. It is also
nonhomogeneous, since the point set has trivial symmetry group.

Part~(3) of \cite[Question~2]{LP} asks for a classification of all
zero-dimensional uniformly distributed measures in $\R^d$, $d\ge2$.
Proposition~\ref{prop:nonhomogeneous-plane} shows that, even in the
plane, such a classification must include periodic sets with more
than one isometry orbit. In our example, the support is the union
of three cosets of the index-five lattice $\ker h$.

\section{Obstructions in higher dimensions}\label{sec:higher}

We give two examples showing why the planar hypothesis is necessary.
Normalized surface area on a sphere rules out a circle conclusion even
for nonatomic measures. A sequence of finite sets shows that exact
equality of ball counts can also lead to a two-point limit.
In this section, $\eps$ is defined using ambient Euclidean balls.

Let $\omega$ be normalized surface area on the sphere of radius
$\frac{1}{2}$ centered at the origin in $\R^3$. This measure is nonatomic,
has barycenter zero, and has support of diameter one. Rotations preserve
$\omega$ and act transitively on its support, so
$\eps(\omega)=\alpha(\omega)=0$.

Embed the sphere in a three-dimensional linear subspace $V_3$ of
$\R^d$, where $d\ge3$. For any affine plane $a+V$ containing a circle,
the intersection $V_3\cap V^\perp$ has dimension at least one.
Choose a unit vector $u$ in this intersection. The points
$\frac{u}{2}$ and $-\frac{u}{2}$ belong to the sphere, and
\[
 \max_{x\in\{\frac{u}{2},-\frac{u}{2}\}}\dist(x,a+V)
 \ge \max\left\{\left|\frac{1}{2}-u\cdot a\right|,
                  \left|-\frac{1}{2}-u\cdot a\right|\right\}
 \ge\frac{1}{2}.
\]
Thus, the sphere has Hausdorff distance at least $\frac{1}{2}$ from
every circle. By \eqref{eq:support-transport}, the same lower bound
holds for the $W_\infty$ distance from $\omega$ to normalized arclength
on that circle.

For the finite example, let $m$ tend to infinity through positive
multiples of six. Set $r_m=\frac{1}{m}$ and
$h_m=(\frac{1}{4}-r_m^2)^{\frac{1}{2}}$. Take two vertically aligned
regular $m$-gons of circumradius $r_m$ in the planes of heights $h_m$
and $-h_m$. Their combined vertex set is
\[
 P_m=\left\{\left(r_m\cos\frac{2\pi j}{m},\,
                     r_m\sin\frac{2\pi j}{m},\,
                     \pm h_m\right):0\le j<m\right\}.
\]
Since $m\ge6$, both $r_m$ and $h_m$ are positive, so $P_m$ has $2m$
points. Every vertex has squared norm $r_m^2+h_m^2=\frac{1}{4}$.
Increasing $j$ by $\frac{m}{2}$ modulo $m$ and reversing the sign of
the height gives its antipode. Hence, the centroid is zero and the
diameter is one.

Rotations through multiples of $\frac{2\pi}{m}$ act transitively on
each layer, while reflection across the plane of height zero
interchanges the two layers. These isometries act transitively on
$P_m$, so the ball counts agree at every vertex. Thus, the uniform
probability measure $\mu_{P_m}$ satisfies
\[
 \eps(\mu_{P_m})=0,\qquad
 \alpha(\mu_{P_m})=\frac{1}{2m}.
\]

Every vertex in the upper layer lies at distance
$\bigl(r_m^2+(\frac{1}{2}-h_m)^2\bigr)^{\frac{1}{2}}\to0$
from $\bigl(0,0,\frac{1}{2}\bigr)$; the same holds for the lower
layer and $\bigl(0,0,-\frac{1}{2}\bigr)$. Thus, the supports converge
in Hausdorff distance to these two poles. Sending each layer to its
pole gives a coupling with displacement tending to zero. Since each
layer has mass $\frac{1}{2}$, the measures $\mu_{P_m}$ converge in
$W_\infty$ and weakly to the measure assigning mass
$\frac{1}{2}$ to each pole.

Finally, consider any matching of $P_m$ to the vertices of a regular
$2m$-gon of circumradius $\frac{1}{2}$ in any affine plane of $\R^d$,
where $d\ge3$. Number the polygon vertices cyclically from $0$ to
$2m-1$. Since $3$ divides $2m$, the vertices numbered $0$,
$\frac{2m}{3}$, and $\frac{4m}{3}$ form an equilateral triangle of
side length $\sin(\frac{\pi}{3})=\frac{\sqrt3}{2}$.
Two of these vertices must be matched to points in the same layer of
$P_m$, whose distance is at most $2r_m$. If $D_m$ is the maximum
displacement in the matching, the triangle inequality gives
\[
 \frac{\sqrt3}{2}\le 2D_m+2r_m,
 \qquad D_m\ge\frac{\sqrt3}{4}-r_m.
\]
This lower bound stays positive as $m\to\infty$, whereas the
right-hand side of \eqref{eq:matching} with $n=2m$, $L=1$, and $k=0$
tends to zero. Thus, the polygon matching conclusion fails in every
ambient dimension $d\ge3$.

\section{Sharpness examples}\label{sec:sharpness}

We give examples showing that both terms in the transport
estimate of Theorem~\ref{thm:main} have optimal order. We also show that
the additive term $\frac{1}{n}$ in Corollary~\ref{cor:polygon} is necessary,
even when all disk counts are equal.

\paragraph{The two terms in the transport estimate.}
\leavevmode
Let $P$ be the vertex set of a regular $n$-gon on $C_{\frac{1}{2}}$,
where $n$ is even. Its centroid is zero and its diameter is one.
Since rotations act transitively on $P$, we have
$\eps(\mu_P)=0$ and $\alpha(\mu_P)=\frac{1}{n}$.
The midpoint of each circular arc between consecutive vertices
has distance $\sin(\frac{\pi}{2n})$ from $P$. By
\eqref{eq:support-transport}, this gives a lower bound for
$W_\infty(\mu_P,\sig)$. For the reverse bound, partition
$C_{\frac{1}{2}}$ into $n$ arcs of angular width $\frac{2\pi}{n}$,
each centered at a vertex, assigning each endpoint to one of the adjacent arcs.
Each arc has mass $\frac{1}{n}$, and every point in it lies within distance
$\sin(\frac{\pi}{2n})$ of the corresponding vertex. Transporting the mass
of each arc to its vertex gives
\[
 W_\infty(\mu_P,\sig)=\sin\!\left(\frac{\pi}{2n}\right)
 \sim\frac{\pi}{2}\,\alpha(\mu_P).
\]

We next give a nonatomic example. Let $\mu$ have density
$1+\eta\cos(2\theta)$ with respect to $\sig$ on $C_{\frac{1}{2}}$,
where $0<\eta<\frac{1}{2}$. This density is positive, integrates to one,
and is invariant under a half-turn. Hence, $\mu$ has full support on
$C_{\frac{1}{2}}$ and barycenter zero. A disk centered at the point of
angle $\phi$, with radius $\sin(\frac{s}{2})$ for $0\le s\le\pi$,
intersects the circle in the arc $[\phi-s,\phi+s]$. Its mass is
\[
 \frac{1}{2\pi}\int_{\phi-s}^{\phi+s}(1+\eta\cos(2\theta))\,d\theta
   =\frac{s}{\pi}+\frac{\eta}{2\pi}\cos(2\phi)\sin(2s).
\]
For fixed $s$, the oscillation in $\phi$ is
$\frac{\eta|\sin(2s)|}{\pi}$, whose maximum is $\frac{\eta}{\pi}$,
attained at $s=\frac{\pi}{4}$. Disks of radius greater than one contain
the entire circle. Thus, $\eps(\mu)=\frac{\eta}{\pi}$.

On $C_{\frac{1}{2}}$, define
$f(\frac{1}{2}\cos\theta,\frac{1}{2}\sin\theta)=\cos(2\theta)$.
This function is $4$-Lipschitz with respect to Euclidean distance, since
\[
 |\cos(2\theta)-\cos(2\phi)|
 \le2|\sin(\theta-\phi)|\le4|\sin((\theta-\phi)/2)|
\]
and $|\sin((\theta-\phi)/2)|$ is the chord length.
Integrating $f(x)-f(y)$ against any coupling of $\mu$ and $\sig$,
and then taking the infimum, gives
\[
 \frac{\eta}{2}
 =\eta\int\cos^2(2\theta)\,d\sig
 =\int f\,d(\mu-\sig)
 \le 4W_\infty(\mu,\sig).
\]
Consequently, $W_\infty(\mu,\sig)\ge\frac{\pi}{8}\eps(\mu)$,
although $\alpha(\mu)=0$. Together, these examples prove that both
terms in Theorem~\ref{thm:main} have optimal order.

\paragraph{The additive term in the polygon matching.}
\leavevmode
Let $m\to\infty$ through even integers and set $n=2m$.
Take a regular $m$-gon on $C_{\frac{1}{2}}$ with a vertex at angle zero,
and rotate a copy by an angle $0<a_m<\frac{2\pi}{m}$, where
$a_m=o(\frac{1}{m})$. The two vertex sets are disjoint, and their union
$P$ has $n$ points. Its centroid is zero, and its diameter is one
because each polygon contains an antipodal pair.
Rotation by $\frac{2\pi}{m}$ acts transitively on each polygon, while
reflection across the line at angle $\frac{a_m}{2}$ interchanges them.
Thus, all points of $P$ have the same disk counts at every radius,
giving $k=0$.

Let $p$ be a vertex of the first polygon and $q$ its rotated copy.
Then
\[
 d_n:=|p-q|=\sin\left(\frac{a_m}{2}\right)
 =o\left(\frac{1}{n}\right).
\]
Consider any matching of $P$ to the vertices of a regular $n$-gon
with circumradius $\rho>0$, without prescribing its center or radius.
Let $D$ be the maximum distance between matched points.
Since $P$ has diameter one, the triangle inequality gives
\[
 1\le 2D+2\rho,
 \qquad\text{so}\qquad
 2\rho\ge 1-2D.
\]
The images $v,w$ of $p,q$ are distinct vertices of the regular
$n$-gon. Consequently,
\[
 2D\ge |v-w|-|p-q|
 \ge 2\rho\sin\left(\frac{\pi}{n}\right)-d_n
 \ge (1-2D)\sin\left(\frac{\pi}{n}\right)-d_n.
\]
Rearranging, we obtain
\[
 D\ge
 \frac{\sin(\pi/n)-d_n}
 {2(1+\sin(\pi/n))}
 =\frac{\frac{\pi}{2}+o(1)}{n}.
\]
Thus, even when all disk counts are equal, an error of order
$1/n$ is necessary in the polygon matching, regardless of
the center and circumradius of the target regular polygon.

\end{document}